\documentclass[11pt,letterpaper]{article}
\usepackage[T1]{fontenc}
\usepackage[utf8]{inputenc}
\usepackage{lmodern,amsmath,amssymb,amsthm,microtype,booktabs,longtable,array,tikz}
\usepackage[margin=1in,top=.91in,bottom=.91in]{geometry}
\usepackage[hidelinks]{hyperref}
\hypersetup{pdftitle={Exact book Ramsey numbers from two-block constructions and the consecutive cases through n = 75},pdfauthor={Juan Luis Linares}}
\definecolor{rojo}{HTML}{C0322B}\definecolor{azul}{HTML}{2F5FA8}
\newtheorem{theorem}{Theorem}[section]
\newtheorem{corollary}[theorem]{Corollary}

\theoremstyle{definition}
\newtheorem{definition}[theorem]{Definition}
\newtheorem{example}[theorem]{Example}
\theoremstyle{remark}
\newtheorem{remark}[theorem]{Remark}
\newcommand{\Z}{\mathbb Z}
\newcolumntype{L}[1]{>{\raggedright\arraybackslash}p{#1}}
\title{Exact book Ramsey numbers from two-block\\ constructions and the consecutive cases\\ through $n=75$}
\author{Juan Luis Linares\\{\small Independent researcher, Chile}\\{\small ORCID \href{https://orcid.org/0009-0007-6510-8409}{0009-0007-6510-8409}}}
\date{30 December 2026}
\begin{document}
\maketitle
\begin{abstract}
Let $B_k$ be the graph formed by $k$ triangles sharing an edge. We give explicit two-block colorings that establish $R(B_{n-1},B_n)=4n-1$ for $n=64,65,68,73,78,81,109$. Together with earlier results, the first four cases establish the equality for every $2\le n\le 75$. We encode a coloring of the complete graph on $2(a+b)$ vertices by two periodic sequences. The coloring avoids a red $B_a$ and a blue $B_b$ precisely when the sum of their autocorrelations is nonpositive at every nonzero shift. Under explicit arithmetic conditions this gives $R(B_a,B_b)=2(a+b)+1$. We certify this value for 65 pairs with $0\le b-a\le 4$. We identify earlier determinations for 29 pairs. For the remaining 36, including the seven cases with $b-a=1$, we found none predating our public reports. This assessment is provisional and remains to be confirmed. We print certificates for these 36 pairs. The colorings were found with S1N, an optimization system created by the author, and all 65 can be checked without it. Lean 4 proofs of the criterion and the 65 equalities accompany the paper.
\end{abstract}



\section{Introduction}

The book $B_k$ consists of $k$ triangles sharing a common edge, called the \emph{spine}. Each triangle is a \emph{page}. The Ramsey number $R(B_a,B_b)$ is the least $N$ such that every red-blue coloring of the edges of the complete graph $K_N$ contains a red $B_a$ or a blue $B_b$. Rousseau and Sheehan initiated the study of these numbers \cite{RS}. Radziszowski surveys the known values and bounds \cite[Section 5.3]{Rad}.

For books of consecutive sizes, Rousseau and Sheehan proved $R(B_{n-1},B_n)\le 4n-1$ \cite{RS}, and Wesley conjectured that equality holds for all $n\ge2$ \cite{Wes,CW}. This paper gives explicit colorings that attain the bound in seven cases.

\begin{theorem}\label{thm:seven}
$R(B_{n-1},B_n)=4n-1$ for $n=64$, $65$, $68$, $73$, $78$, $81$ and $109$. The values are $255$, $259$, $271$, $291$, $311$, $323$ and $435$, respectively.
\end{theorem}

For example, when $n=64$ we color the $32{,}131$ edges of $K_{254}$. Each red edge lies in at most $62$ red triangles and each blue edge in at most $63$ blue triangles. This proves the lower bound $255$. The upper bound is that of Rousseau and Sheehan. Example~\ref{ex:255} gives the two sets that specify all the edge colors.

\begin{samepage}
\begin{corollary}\label{cor:range}
For every $2\le n\le 75$, we have $R(B_{n-1},B_n)=4n-1$.
\end{corollary}
\begin{proof}
Of the $74$ indices in this interval, Chung and Wesley \cite[Appendix A, v1]{CW} record the equality for $70$. The missing indices are $64,65,68,73$, all covered by Theorem~\ref{thm:seven}.
\end{proof}
\end{samepage}

\subsection{Earlier work and scope}
All seven indices in Theorem~\ref{thm:seven} were listed as open in \cite[Appendix A, v1]{CW}. Wesley maintains an online table \cite{WesTable}. For $n=2,3,4,5$ the constructions are due to Chv\'atal and Harary, Clancy, Shao, Xu, Bao and Pan, and Wesley, respectively \cite[Appendix A]{CW}. Two-block circulant constructions occur already in \cite{RS}. Wesley \cite{Wes} and, independently, Lidick\'y, McKinley, Pfender and Van Overberghe \cite{LMPV} developed this approach further. The latter established equality for $n\le21$, and Wesley obtained it for $n\le20$ and for an infinite family. Turturean gave constructions for all $n\le56$ \cite{Tur} and Aybar for all $n\le34$ \cite{Ayb}. Bhattacharjee gave constructions for $n=58$ and $n=67$ \cite{Bha}, and Chung, Du and Wesley also gave one for $n=67$ and announced several infinite families \cite{CDW}, which Chung and Wesley then proved \cite{CW}. Chung and Wesley credit constructions for $n=60,72$ to Wesley and an independent construction for $n=70$ to Price \cite{CW}. Ardila \cite{Ard5q} and Li \cite{Li} settled $n=103$ and $n=183$.

The construction uses two complementary circulant graphs and a third circulant pattern between them. Ardila \cite{ArdD,ArdO} and Henriksson \cite{Hen} gave equivalent tests for this type of coloring. Ardila also gave a two-sequence test for the case $b-a=2$ with $b$ even and $r=-1$ in our notation \cite[Theorem 5]{ArdO}. We use a single rule for the entry at zero to treat all differences $d=b-a$ in the same way. Summing the resulting inequalities gives the hypothesis of a classical upper bound. Table~\ref{tab:cond} identifies the stronger upper bounds used for exact values.

Our $65$ pairs span five differences. Only seven are consecutive. Table~\ref{tab:values} distinguishes $29$ pairs already determined by other authors from the $36$ pairs for which we found no determination predating our reports of 19, 26 and 28 December 2026 \cite{LinNotes}. The $36$ certificates in Appendix~\ref{app:sets} establish lower bounds regardless of priority.

\subsection{What is claimed, and how firmly}\label{sec:status}
Whether a statement is \emph{correct} can be checked from this paper. Whether it is \emph{new} depends on a literature that grew very quickly during 2026, much of it in repositories and preprints without peer review. We make no absolute claim of priority. Where we say that no earlier source was found, we mean that our search, last updated on 30 December 2026, did not find a publication, proof or certificate dated before the corresponding reports \cite{LinNotes} or, for the general theorem, before our original report of 28 December 2026 (\href{https://doi.org/10.5281/zenodo.25735839}{doi:10.5281/zenodo.25735839}). This remains to be confirmed, and we will gladly correct the attribution if an earlier source is brought to our attention. Table~\ref{tab:status} applies this to each result.

\begin{table}[ht]
\centering\small
\caption{Origin and status of each result.}\label{tab:status}
\begin{tabular}{@{}L{.29\linewidth}L{.36\linewidth}L{.28\linewidth}@{}}
\toprule
Result & What was known before & Status of the rest \\
\midrule
Two-block criterion, Theorem~\ref{thm:main}, condition \eqref{eq:crit} & Equivalent criteria in \cite{ArdD,ArdO,Hen}; for $d=2$, $b$ even and $r=-1$, an equivalent two-sequence form in \cite[Theorem 5]{ArdO} & Statement with a single pair of sequences for every $d$: no earlier source found, to be confirmed \\
Bounds, Theorem~\ref{thm:main}(a) & The upper bound is classical \cite{RS,Par,Rad}; both bounds for an infinite family in \cite[Theorem 4]{ArdO} & Deduction of the hypothesis of the upper bound from \eqref{eq:crit}: no earlier source found, to be confirmed \\
Inequality, Theorem~\ref{thm:main}(b) & Follows in a few lines from known identities; equivalent slack for $d=2$ and even $b$ in \cite[proof of Theorem 5(2c)]{ArdO} & General form: no earlier source found, to be confirmed \\
Exact values, Theorem~\ref{thm:main}(c) & All the upper bounds are due to others; see Table~\ref{tab:cond} & Combined statement: no earlier source found, to be confirmed \\
Seven values, Theorem~\ref{thm:seven} & Listed as open in \cite[v1, Appendix A]{CW} & No earlier determination found, to be confirmed \\
$29$ values with $d\in\{0,2,3,4\}$, Theorem~\ref{thm:values} & --- & No earlier determination found, to be confirmed \\
The other $29$ values with $d\in\{3,4\}$ & Determined earlier in \cite{Late52}, and $14$ of them appear in the earlier repository \cite{Max} & Not claimed \\
\bottomrule
\end{tabular}
\end{table}

\subsection{The role of S1N}

We found the colorings with S1N, an artificial intelligence system for heuristic optimization created by the author. S1N is a collection of search programs. It is not a language model, and the search routines used here did not employ machine learning. It searches over finite sets of residues and tests how far a candidate is from meeting the page bounds. Section~\ref{sec:search} describes the search. The proof of each lower bound uses only the final sets.

\section{Definitions}\label{sec:def}

Let $1\le a\le b$ be integers, and set $m=a+b$ and $d=b-a$. Let $A,B\subseteq\Z_m$ with $A=-A$, $0\notin A$ and $|B|=a$.

\begin{definition}[Circulant and block-circulant graphs]
A graph on $m$ vertices is \emph{circulant} if its vertices can be labeled by $\Z_m$ so that $i$ and $k$ are adjacent exactly when $k-i$ lies in a fixed symmetric set not containing $0$. Each row of its adjacency matrix is then the previous row shifted cyclically by one place. A graph on $2m$ vertices is \emph{block-circulant with two blocks} if its vertices can be labeled $x_i,y_i$ $(i\in\Z_m)$ so that its adjacency matrix consists of four circulant blocks of size $m$ \cite{Wes}. Each half then induces a circulant graph, and whether $x_i$ and $y_k$ are adjacent depends only on $k-i$.
\end{definition}

\begin{definition}[The coloring]\label{def:col}
Take vertices $x_i$ and $y_i$ for $i\in\Z_m$. For $i\ne k$, the edge $x_ix_k$ is red if $k-i\in A$, and the edge $y_iy_k$ is red if $k-i\notin A$. The edge $x_iy_k$ is red if $k-i\in B$. All other edges are blue.
\end{definition}

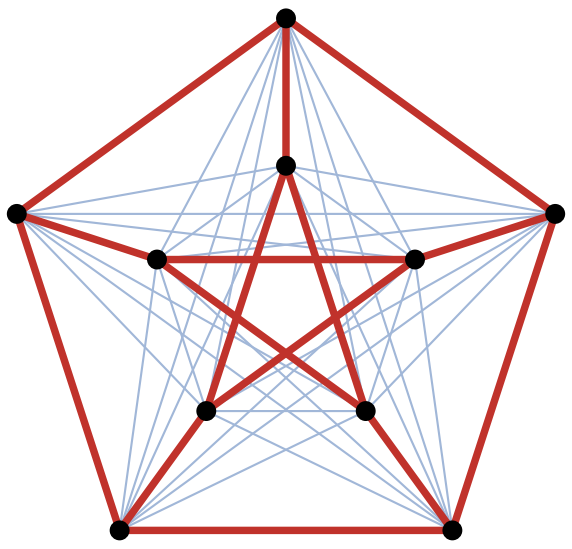
\begin{figure}[ht]
\centering
\begin{tikzpicture}[scale=.78]
\draw[azul!45,line width=.4pt] (1.411,-1.942)--(0.000,2.400);
\draw[azul!45,line width=.4pt] (-1.411,-1.942)--(0.000,2.400);
\draw[azul!45,line width=.4pt] (-1.411,-1.942)--(2.283,0.742);
\draw[azul!45,line width=.4pt] (-2.283,0.742)--(2.283,0.742);
\draw[azul!45,line width=.4pt] (-2.283,0.742)--(1.411,-1.942);
\draw[azul!45,line width=.4pt] (0.000,1.150)--(2.283,0.742);
\draw[azul!45,line width=.4pt] (0.000,1.150)--(1.411,-1.942);
\draw[azul!45,line width=.4pt] (0.000,1.150)--(-1.411,-1.942);
\draw[azul!45,line width=.4pt] (0.000,1.150)--(-2.283,0.742);
\draw[azul!45,line width=.4pt] (1.094,0.355)--(0.000,2.400);
\draw[azul!45,line width=.4pt] (1.094,0.355)--(1.411,-1.942);
\draw[azul!45,line width=.4pt] (1.094,0.355)--(-1.411,-1.942);
\draw[azul!45,line width=.4pt] (1.094,0.355)--(-2.283,0.742);
\draw[azul!45,line width=.4pt] (1.094,0.355)--(0.000,1.150);
\draw[azul!45,line width=.4pt] (0.676,-0.930)--(0.000,2.400);
\draw[azul!45,line width=.4pt] (0.676,-0.930)--(2.283,0.742);
\draw[azul!45,line width=.4pt] (0.676,-0.930)--(-1.411,-1.942);
\draw[azul!45,line width=.4pt] (0.676,-0.930)--(-2.283,0.742);
\draw[azul!45,line width=.4pt] (0.676,-0.930)--(1.094,0.355);
\draw[azul!45,line width=.4pt] (-0.676,-0.930)--(0.000,2.400);
\draw[azul!45,line width=.4pt] (-0.676,-0.930)--(2.283,0.742);
\draw[azul!45,line width=.4pt] (-0.676,-0.930)--(1.411,-1.942);
\draw[azul!45,line width=.4pt] (-0.676,-0.930)--(-2.283,0.742);
\draw[azul!45,line width=.4pt] (-0.676,-0.930)--(0.676,-0.930);
\draw[azul!45,line width=.4pt] (-1.094,0.355)--(0.000,2.400);
\draw[azul!45,line width=.4pt] (-1.094,0.355)--(2.283,0.742);
\draw[azul!45,line width=.4pt] (-1.094,0.355)--(1.411,-1.942);
\draw[azul!45,line width=.4pt] (-1.094,0.355)--(-1.411,-1.942);
\draw[azul!45,line width=.4pt] (-1.094,0.355)--(0.000,1.150);
\draw[azul!45,line width=.4pt] (-1.094,0.355)--(-0.676,-0.930);
\draw[rojo,line width=1.4pt] (2.283,0.742)--(0.000,2.400);
\draw[rojo,line width=1.4pt] (1.411,-1.942)--(2.283,0.742);
\draw[rojo,line width=1.4pt] (-1.411,-1.942)--(1.411,-1.942);
\draw[rojo,line width=1.4pt] (-2.283,0.742)--(0.000,2.400);
\draw[rojo,line width=1.4pt] (-2.283,0.742)--(-1.411,-1.942);
\draw[rojo,line width=1.4pt] (0.000,1.150)--(0.000,2.400);
\draw[rojo,line width=1.4pt] (1.094,0.355)--(2.283,0.742);
\draw[rojo,line width=1.4pt] (0.676,-0.930)--(1.411,-1.942);
\draw[rojo,line width=1.4pt] (0.676,-0.930)--(0.000,1.150);
\draw[rojo,line width=1.4pt] (-0.676,-0.930)--(-1.411,-1.942);
\draw[rojo,line width=1.4pt] (-0.676,-0.930)--(0.000,1.150);
\draw[rojo,line width=1.4pt] (-0.676,-0.930)--(1.094,0.355);
\draw[rojo,line width=1.4pt] (-1.094,0.355)--(-2.283,0.742);
\draw[rojo,line width=1.4pt] (-1.094,0.355)--(1.094,0.355);
\draw[rojo,line width=1.4pt] (-1.094,0.355)--(0.676,-0.930);
\fill (0.000,2.400) circle (2.4pt);
\fill (0.000,1.150) circle (2.4pt);
\fill (2.283,0.742) circle (2.4pt);
\fill (1.094,0.355) circle (2.4pt);
\fill (1.411,-1.942) circle (2.4pt);
\fill (0.676,-0.930) circle (2.4pt);
\fill (-1.411,-1.942) circle (2.4pt);
\fill (-0.676,-0.930) circle (2.4pt);
\fill (-2.283,0.742) circle (2.4pt);
\fill (-1.094,0.355) circle (2.4pt);
\end{tikzpicture}
\caption{The coloring for $a=1$ and $b=4$, with $m=5$, $A=\{1,4\}$ and $B=\{0\}$. The red (thick) edges form the Petersen graph. There are no red triangles, and no blue edge lies in more than three blue triangles. By Theorem~\ref{thm:main}, $R(B_1,B_4)=11$, a known value \cite{RS}.}\label{fig:petersen}
\end{figure}

This is a coloring of $K_{2(a+b)}$. The red graph is block-circulant with two blocks, as in \cite{Wes,LMPV}, and its two halves are complementary, as in \cite[Lemma 1]{ArdD}, \cite[Lemma 1]{ArdO} and \cite[Section 2]{Hen}. Figure~\ref{fig:petersen} shows a small case.

\begin{definition}[The two sequences]
Define $P,Q:\Z_m\to\Z$ by
\begin{equation}\label{eq:PQ}
\begin{aligned}
P(0)&=r:=2|A|-m+1, & P(j)&=\begin{cases}+1&j\in A\\-1&j\notin A\end{cases}\quad(j\ne0), & Q(j)&=\begin{cases}+1&j\in B\\-1&j\notin B.\end{cases}
\end{aligned}
\end{equation}
For $F:\Z_m\to\Z$, the \emph{periodic autocorrelation} is $C_F(j)=\sum_{i\in\Z_m}F(i)F(i+j)$.
\end{definition}

The entry $r$ at index zero lets a single sum contain the terms that appear separately in \cite[eqs.\ (5), (6)]{ArdD} and \cite[eq.\ (9)]{ArdO}.

\section{The criterion}

\begin{theorem}\label{thm:main}
The coloring of Definition~\ref{def:col} contains neither a red $B_a$ nor a blue $B_b$ if and only if
\begin{equation}\label{eq:crit}
C_P(j)+C_Q(j)\le0\qquad\text{for all }j\ne0.
\end{equation}
If \eqref{eq:crit} holds, then
\begin{enumerate}
\item[\textup{(a)}] $2(a+b)+1\le R(B_a,B_b)\le2(a+b)+2$,
\item[\textup{(b)}] $d^2+3r^2\le2(a+b)-1$,
\item[\textup{(c)}] $R(B_a,B_b)=2(a+b)+1$ in the cases of Table~\ref{tab:cond}.
\end{enumerate}
\end{theorem}

\begin{table}[ht]
\centering\small
\caption{Conditions under which \eqref{eq:crit} determines the exact value.}\label{tab:cond}
\begin{tabular}{@{}clll@{}}
\toprule
$d$ & $R(B_a,B_b)$ & Condition on $b$ & Source of the upper bound \\
\midrule
0 & $4b+1$ & a prime $p\equiv3\pmod4$ divides $4b+1$ exactly once & \cite{RS}, \cite[5.3(g)]{Rad} \\
1 & $4b-1$ & none & \cite{RS}, \cite[5.3(h)]{Rad} \\
2 & $4b-3$ & $b\ne6$ & \cite[Theorem 1.2]{DL} \\
3 & $4b-5$ & $b-1$ is not a perfect square & \cite[Theorem 1]{ArdD} \\
4 & $4b-7$ & $b$ even, $b\ne70$ & \cite[Theorem 1]{ArdO} \\
\bottomrule
\end{tabular}
\end{table}

\begin{example}[$R(B_{63},B_{64})=255$]\label{ex:255}
Here $m=127$. Let
\begin{align*}
A=\pm\{&1,2,4,5,10,11,12,13,14,16,19,21,22,25,26,27,29,\\
&30,32,34,35,38,39,40,47,51,54,57,58,59,61\},\\
B=\{&0,2,6,7,8,10,11,13,14,17,18,21,23,24,25,26,27,\\
&28,30,31,33,35,39,40,44,46,52,53,56,57,58,60,62,63,\\
&73,74,75,76,80,82,83,84,86,88,90,94,95,96,97,99,100,\\
&101,102,104,105,106,110,115,117,120,121,125,126\}.
\end{align*}
Then $|A|=62$, $|B|=63$ and $r=-2$. Since $C_F(j)=C_F(-j)$ for every sequence $F$, condition \eqref{eq:crit} consists of $63$ integer inequalities, and all of them hold. Counting triangles directly over the $32{,}131$ edges of $K_{254}$ gives at most $62$ red pages on a red edge and at most $63$ blue pages on a blue edge. Hence $R(B_{63},B_{64})\ge255$, and the bound of Rousseau and Sheehan gives equality.
\end{example}

\begin{remark}
An independent Lean proof for $d=4$ covers $b\ge5$ of both parities with $b\ne70$ \cite{Laser}. For $d=4$ and $b$ odd, $R(B_a,B_b)\le4b-7$ also holds \cite{TM,Laser}, so \eqref{eq:crit} again gives the exact value. That case is not part of the formal verification described here.
\end{remark}

\begin{remark}
Example~\ref{ex:255} attains the lower endpoint in (a). The extra conditions for (c) matter. For instance, for $(a,b)=(7,10)$ the sets $A=\{\pm1,\pm2,\pm3,\pm7\}$ and $B=\{0,1,2,4,6,9,12\}$ satisfy \eqref{eq:crit}, yet $R(B_7,B_{10})=36=2(a+b)+2$ \cite[Table IXa]{Rad}. Here $b-1$ is a perfect square.
\end{remark}

\section{Proof of Theorem \ref{thm:main}}

\subsection{Pages and signs}
Consider a red-blue coloring of $K_N$. Set $s_{xy}=1$ if $xy$ is red, $s_{xy}=-1$ if it is blue, and $s_{xx}=0$. Let $\delta_x=\sum_zs_{xz}$, and let $p(xy)$ be the number of monochromatic triangles containing $xy$. Then \cite[Lemma 7]{CW}, \cite[eq.\ (2)]{ArdO}
\begin{equation}\label{eq:pages}
4\,p(xy)=N-4+s_{xy}(\delta_x+\delta_y)+\sum_zs_{xz}s_{yz}.
\end{equation}

Indeed, for $z\notin\{x,y\}$ the indicator of a monochromatic triangle on $x,y,z$ is
$(1+s_{xy}s_{xz})(1+s_{xy}s_{yz})/4$. Summing over $z$ and removing the two contributions of $xy$ in the degree sums gives \eqref{eq:pages}.

\subsection{Edges between the blocks}
Let $F$ be $P$ with $F(0)=0$ in place of $P(0)=r$. Write $H_{ik}=F(k-i)$ and $T_{ik}=Q(k-i)$. The sign matrix is
\[
  S=\begin{pmatrix}H&T\\ T^{\mathsf T}&-H\end{pmatrix}.
\]
The row sums are $r-d$ in the first block and $-r-d$ in the second. Since circulant matrices commute, the upper right block of $S^2$ is $HT-TH=0$. Thus \eqref{eq:pages} gives the familiar cross-edge counts \cite[Lemma 1]{ArdO}, \cite[Section 2]{Hen}
\begin{equation}\label{eq:cross}
p(xy)=a-1\ \text{ if $xy$ is red},\qquad p(xy)=b-1\ \text{ if $xy$ is blue}.
\end{equation}
These edges always attain the largest permitted value, whatever $A$ and $B$ are.

\subsection{Edges inside a block}
For $j=k-i\ne0$, symmetry of $F$ gives $C_P(j)=C_F(j)+2rF(j)$. At displacement $j$ both diagonal blocks of $S^2$ have entry $C_F(j)+C_Q(j)$. In the two blocks the edge signs are $F(j)$ and $-F(j)$, respectively, so the term involving $r$ in \eqref{eq:pages} contributes $2rF(j)$ in either block. Consequently
\begin{equation}\label{eq:inside}
p(xy)=p_{\max}+\tfrac14\bigl(C_P(j)+C_Q(j)\bigr),\qquad p_{\max}=\begin{cases}a-1&\text{red}\\b-1&\text{blue.}\end{cases}
\end{equation}
By \eqref{eq:cross} and \eqref{eq:inside}, the coloring has no forbidden book if and only if \eqref{eq:crit} holds. Since it has $2(a+b)$ vertices, \eqref{eq:crit} implies $R(B_a,B_b)\ge2(a+b)+1$.

\subsection{Part (b)}
For any sequence $G$, summing $C_G(j)$ over all shifts counts every ordered product $G(i)G(k)$ once and gives $(\sum_iG(i))^2$. The entries of $P$ and $Q$ sum to $2r$ and $-d$, while $C_P(0)=r^2+m-1$ and $C_Q(0)=m$. Therefore
\begin{equation}\label{eq:sum}
\sum_{j\ne0}\bigl(C_P(j)+C_Q(j)\bigr)=d^2+3r^2-\bigl(2(a+b)-1\bigr).
\end{equation}
Under \eqref{eq:crit} the left-hand side is nonpositive, which proves (b).

\subsection{The upper bound}
For any coloring of $K_N$, define the \emph{slack} of an edge $xy$ as $a-1-p(xy)$ if it is red and $b-1-p(xy)$ if it is blue, and let $W$ be the sum of all slacks. Summing \eqref{eq:pages} over the edges gives, by Goodman's count \cite{Goo} in the form of \cite[Theorem 1]{ArdD},
\begin{equation}\label{eq:W}
8W=\sum_x\Bigl[(N-1)\bigl(2(a+b)+1-N\bigr)-2d\,\delta_x-3\delta_x^2\Bigr].
\end{equation}
For $N=2(a+b)+2$, completing the square bounds each summand above by $d^2/3-(2(a+b)+1)$. Avoiding both books would require $W\ge0$. This gives the classical bound \cite[5.3(k)]{Rad}, attributed to Rousseau and Sheehan \cite{RS} and Parsons \cite{Par},
\begin{equation}\label{eq:classical}
R(B_a,B_b)\le2(a+b)+2\qquad\text{if }d^2<3\bigl(2(a+b)+1\bigr).
\end{equation}
Its hypothesis follows from (b), so \eqref{eq:crit} implies both inequalities in (a).

\subsection{The exact value}
For $d=1$, the bound of Rousseau and Sheehan \cite{RS} already gives (c). We record the common argument behind the upper bounds in Table~\ref{tab:cond} to describe the formal proof. For $N=2(a+b)+1$, \eqref{eq:W} reduces to
\begin{equation}\label{eq:W1}
8W=-\sum_x\delta_x(3\delta_x+2d),\qquad \delta_x\text{ even}.
\end{equation}
Suppose the coloring contains neither book. Then every edge has nonnegative slack, so $W\ge0$.
\begin{itemize}
\item If $d\in\{0,1,2\}$, \eqref{eq:W1} forces $\delta_x=0$ at every vertex and $W=0$.
\item If $d=3$, each $\delta_x$ is $0$ or $-2$, and $W=0$. Put $D_0=\operatorname{diag}(\delta_x)$ and let $J$ be the all-ones matrix. Since every edge has zero slack, \eqref{eq:pages} gives
\[
 S^2=NI-J-6S-D_0 S-SD_0.
\]
Comparing $SS^2$ and $S^2S$ entrywise yields
$(\delta_x-\delta_z)((S^2)_{xz}-1)=0$. If $\delta_x\ne\delta_z$, the entry $(S^2)_{xz}$ would be $3$ or $-5$, a contradiction. Thus $\delta_x$ is constant. The value $0$ would give the odd red degree $2b-3$ on an odd number of vertices, so $\delta_x=-2$ everywhere.
\item If $d=4$ and $b$ is even, let $t$ be the number of vertices with $\delta_x=-2$. Each contributes $4$ to the right-hand side of \eqref{eq:W1} and no other vertex contributes a positive amount, so $8W\le4t$. At such a vertex both degrees and both page bounds $a-1$, $b-1$ are odd. In each color the sum of the page counts of the edges at $x$ is even, since every monochromatic triangle at $x$ is counted twice. Hence at least one page is missing in each color, and $2W\ge2t$. It follows that $t=0$, $W=0$ and $\delta_x=0$ everywhere.
\end{itemize}
In all cases $\delta_x$ is constant and every edge has zero slack, so the red graph is strongly regular, and the multiplicities of its two nontrivial eigenvalues are integers \cite{BvM}. If $\delta_x=0$, its parameters are $(2m+1,m,a-1,b)$ and the multiplicities are $m\pm md/D$ with $D=\sqrt{d^2+2m+1}$. For $d=1$, $d=2$, and $d=4$ with $b$ even, $D$ must be an integer dividing $2md=d(D^2-d^2-1)$, hence
\begin{equation}\label{eq:div}
\sqrt{d^2+2(a+b)+1}\ \text{ must be an integer dividing }\ d(d^2+1).
\end{equation}
For these values of $d$, $d(d^2+1)$ is $2$, $10$ and $68$, so only $b=1$, $b=6$ and $b=70$ remain. The first would give $a=0$. For $d=3$ the parameters are $(4b-5,2b-4,b-4,b-2)$ and the multiplicities are $2b-3\pm\sqrt{b-1}$, which requires $b-1$ to be a perfect square. For $d=0$ the red graph would be a conference graph, so $4b+1$ would be a sum of two squares \cite{vLS}, which the condition in Table~\ref{tab:cond} rules out. Hence in every case of Table~\ref{tab:cond} each coloring of $K_{2(a+b)+1}$ contains one of the two books, and (c) follows. \qed

\subsection{Formal verification}\label{sec:lean}
Theorem~\ref{thm:main}, with all the cases of Table~\ref{tab:cond}, is proved in Lean~4 \cite{Lean} with mathlib \cite{mathlib} for all integers $1\le a\le b$, and so is each value of Theorem~\ref{thm:values}. The program \emph{leanchecker} then rechecked the proofs in the Lean kernel. The formalization covers the mathematics. It says nothing about priority, and it does not cover Corollary~\ref{cor:range}, which relies on values obtained by others.

\section{Results}\label{sec:results}

\begin{theorem}\label{thm:values}
For the $65$ pairs $(a,b)$ of Table~\ref{tab:values}, $R(B_a,B_b)=2(a+b)+1$.
\end{theorem}

\begin{proof}
For each pair the accompanying sets satisfy \eqref{eq:crit}. To check the arithmetic hypotheses of Table~\ref{tab:cond}, for $d=0$ take the primes $3,3,7,3,11,3$ in the order of Table~\ref{tab:values}. Each divides the indicated value exactly once. The row $d=1$ is unconditional. For $d=2$ every $b$ is at least $32$. For $d=3$ the numbers $b-1$ lie between $14$ and $44$ and omit $16,25,36$. For $d=4$ every $b$ is even and at most $44$. Theorem~\ref{thm:main}(c) now gives the result, including Theorem~\ref{thm:seven} in the row $d=1$.
\end{proof}

\begin{table}[ht]
\centering\small
\caption{The $65$ certified pairs. Recover $b=(R-1+2d)/4$ and $a=b-d$. An asterisk marks a determination in \cite{Late52}. The other $36$ pairs, distributed as $6,7,11,7,5$ by increasing $d$, have their certificates printed in Appendix~\ref{app:sets}. For them we found no earlier determination, which remains to be confirmed.}\label{tab:values}
\begin{tabular}{@{}ccL{.8\linewidth}@{}}
\toprule
$d$ & Pairs & $R(B_a,B_b)=2(a+b)+1$ \\
\midrule
0 & 6 & 129, 141, 161, 177, 209, 249 \\
1 & 7 & 255, 259, 271, 291, 311, 323, 435 \\
2 & 11 & 125, 133, 141, 149, 157, 173, 181, 197, 229, 245, 269 \\
3 & 24 & 55*, 67*, 71*, 79*, 87*, 91*, 95*, 103*, 107*, 111*, 115*, 119*, 123*, 127*, 131*, 135, 139*, 147*, 151, 155, 159, 167, 171, 175 \\
4 & 17 & 41*, 49*, 57*, 65*, 73*, 81*, 89*, 97*, 105*, 113*, 121*, 129*, 137, 145, 153, 161, 169 \\
\bottomrule
\end{tabular}
\end{table}

All $29$ marked pairs appear in \cite{Late52} (20 December 2026), and $14$ also appear in \cite{Max} (17 December). Our comparison included \cite{Rad,ArdD,ArdO,Hen,Max,Ham,Leaps,Late52}. The $36$ unmarked pairs give $34$ distinct integers. Both $141$ and $161$ occur twice among them.

\subsection{Relation to the known families}
A \emph{conference graph} on $v$ vertices is a strongly regular graph with parameters $\bigl(v,\frac{v-1}2,\frac{v-5}4,\frac{v-1}4\bigr)$. Its order must be $1$ modulo $4$ and a sum of two squares \cite{vLS}. Table~\ref{tab:fam} compares our $36$ pairs with several known constructions. It gives necessary tests for applying those constructions to these pairs.

{\small
\renewcommand{\arraystretch}{1.08}\begin{longtable}{@{}cL{.17\linewidth}L{.37\linewidth}L{.34\linewidth}@{}}
\caption{Comparison of the $36$ pairs with selected families and bounds.}\label{tab:fam}\\
\toprule
$d$ & Source & What the family requires & What happens in our cases \\
\midrule
\endfirsthead
\toprule
$d$ & Source & What the family requires & What happens in our cases \\
\midrule
\endhead
\bottomrule
\endlastfoot
0 & \cite{RS,Kov} & a conference graph on $4b+1$ vertices, giving $4b+2$ & none of our orders $4b+1$ is a sum of two squares \\
0 & \cite[Theorem 1.1]{DL} & a conference graph on $b$ or $2b-1$ vertices & no $b$ or $2b-1$ meets both necessary conditions \\
0 & \cite{ArdD} & $b$ odd and $2b+1$ a prime power $\equiv3\pmod8$ & only $b=35$ is odd, and $71\equiv7\pmod8$ \\
0 & \cite{ArdD} & $b=2q$, with $q$ odd and a symmetric-skew Legendre pair of order $q$ & only $62=2\cdot31$ has this form, so this route requires a pair of order $31$ \\
0 & \cite{ArdD}, \cite[Theorem 5]{ArdO} & $b=2q$, with $q=x^2+4\equiv5\pmod8$ a prime power, or $b=s^2$, with $s\equiv3\pmod4$ a prime power & none \\
1 & \cite{Wes} & $2b-1$ a prime power $\equiv1\pmod4$ & $127\equiv3\pmod4$ and the other six are not prime powers \\
1 & \cite[Theorem 2]{CW} & a conference graph on $2b-1$ vertices & only $145$ meets the necessary conditions, and we know of no such graph \\
1 & \cite[Theorem 3]{CW} & a conference graph on $b-1$ vertices & none meets the necessary conditions \\
1 & \cite[Theorem 4]{CW} & $2b-1$ a prime power $\equiv3\pmod8$ & $127\equiv7\pmod8$ and the others are not prime powers \\
1 & \cite[Theorem 5]{CW} & $2b-1=\frac{t(t-1)}2$, with $t\ge7$ a prime power $\equiv3\pmod4$ & $16b-7$ would have to be a square, and it is not \\
1 & \cite{Tur,Ayb}, based on \cite{Sze} & $4b-1$ a prime power $\equiv3\pmod8$ & $271$ and $311$ are $7$ modulo $8$ and the others are not prime powers \\
1 & \cite{Tur} & $2b-1=u^4$ or $9u^4$ & none \\
1 & \cite{Ard5q} & $2b-1=5q$, with $q\equiv1\pmod8$ a prime power and a condition on its Dickson representation & $135$, $145$ and $155$ give $q=27$, $29$ and $31$. The others are not multiples of $5$ \\
1, 3 & \cite[Theorems 3, 4]{ArdO} & $a+b=q^2$, with $q\equiv3\pmod4$ a prime power and $d\le q$, or $d=3$ and $a+b=3^{2k}$ & no sum $a+b$ is a square \\
2 & \cite{ArdD,DL}, \cite[Theorem 4]{ArdO} & all those we found give $b$ odd & our eleven values of $b$ are even \\
3 & \cite[Theorem 1]{ArdD} & a symmetric Hadamard matrix of order $4(b-1)$ with constant diagonal, giving $4b-4$ & none of our values $b-1$ is a square \\
4 & \cite[Theorem 1]{ArdO} & for the upper bound, $b$ even and $b\ne70$ & the five lower bounds come from our certificates \\
\end{longtable}}

Two cases deserve special mention. For $R(B_{62},B_{62})=249$, the route through \cite[Theorem 3]{ArdD} would require a symmetric-skew Legendre pair of order $31$. For $R(B_{72},B_{73})=291$, the route through \cite[Theorem 2]{CW} would require a conference graph of order $145$. The arithmetic tests alone do not rule out the latter graph. Our certificates prove the two lower bounds without either existence assumption.

\subsection{Ranges without gaps}
Together with the values of others, our certificates complete the ranges of Table~\ref{tab:ranges}. The ranges are finite, and no infinite family follows from them.

\begin{table}[ht]
\centering\small
\caption{Ranges in which all values are known.}\label{tab:ranges}
\begin{tabular}{@{}cL{.23\linewidth}L{.24\linewidth}L{.2\linewidth}L{.19\linewidth}@{}}
\toprule
$d$ & Range & $R(B_a,B_b)$ & $b$ from this paper & Sources of the others \\
\midrule
1 & all $b$ from 2 to 75 & $4b-1$ & 64, 65, 68, 73 & \cite[Appendix A]{CW}, \cite{WesTable} \\
2 & even $b$ from 22 to 40 & $4b-3$ & 32, 34, 36, 38, 40 & \cite[Theorem 5]{ArdO} \\
3 & all $b$ from 12 to 45 & $4b-4$ if $b=17$, $26$ or $37$, and $4b-5$ otherwise & 35, 39, 40, 41, 43, 44, 45 & \cite[Theorem 1]{ArdD}, \cite[Theorem 3]{ArdO}, \cite{Max,Late52} \\
4 & all $b$ from 11 to 36 and even $b$ from 38 to 44 & $4b-7$ & 36, 38, 40, 42, 44 & \cite{Max,Late52} \\
\bottomrule
\end{tabular}
\end{table}
\subsection{Direct verification}
An edge count checks the lower bounds without using the autocorrelation formula. The following procedure takes the residues in the certificate files as input. The two vertex sets are indexed by $0,\ldots,m-1$. In a cross edge, write the $x$-vertex first regardless of how the edge was read.

\begin{quote}\small
\textbf{Input.} Integers $1\le a\le b$ and sets $A,B\subseteq\Z_{a+b}$.\\
Check $A=-A$, $0\notin A$ and $|B|=a$.\\
Build the symmetric color matrix $M$ by Definition~\ref{def:col}.\\
For each unordered pair of distinct vertices $u,v$ do\\
\hspace*{1.1em} $c\gets M_{uv}$ and $p\gets 0$.\\
\hspace*{1.1em} For each vertex $w\notin\{u,v\}$ do\\
\hspace*{2.2em} If $M_{uw}=M_{vw}=c$, increase $p$ by one.\\
\hspace*{1.1em} Reject if $c$ is red and $p\ge a$, or if $c$ is blue and $p\ge b$.\\
Accept when all pairs have passed.
\end{quote}

The direct count examined $770{,}454$ edges in the $36$ unmarked pairs and $911{,}621$ edges in all $65$ pairs. Every coloring passed. A separate computation of \eqref{eq:crit} agreed in every case. The arithmetic checks in the proof of Theorem~\ref{thm:values} supply the upper bounds needed for equality.

\section{Finding the colorings}\label{sec:search}
By Theorem~\ref{thm:main} it suffices to find $A$ and $B$ satisfying \eqref{eq:crit}. For $R(B_{108},B_{109})$, for instance, a coloring of the $93{,}961$ edges of $K_{434}$ reduces to two sequences of length $217$ and $108$ inequalities.
The symmetry $C_F(j)=C_F(-j)$ lets us measure the total excess in pages by
\begin{equation}\label{eq:score}
 E(A,B)=\frac14\sum_{j=1}^{\lfloor m/2\rfloor}
 \max\{0,C_P(j)+C_Q(j)\}.
\end{equation}
Thus $E=0$ is an exact test for success. A positive value counts excess pages over representative shifts. It is not a count of distinct forbidden subgraphs.

With $A$ fixed, one possible move exchanges an element of $B$ with a residue outside $B$, preserving $|B|=a$. For $n=64,65,68,73$ we used tabu search \cite{Glo}, temporarily excluding recent moves to discourage cycling. For $n=78,81,109$ we used random moves with Metropolis acceptance \cite{Met}, which can accept a deterioration and thereby leave a local minimum. These three constructions use additional symmetry. At other differences we also allowed changes to $A$ preserving $A=-A$ and $0\notin A$. The search used several heuristics. Equation~\eqref{eq:score} describes the common target, independently of how moves were ranked. Appendix~\ref{app:runs} reports a comparison on smaller instances.

\section{Limits and the next consecutive case}
The criterion tests proposed sets. It does not guarantee their existence. For example, $d^2>2(a+b)-1$ excludes the entire construction by Theorem~\ref{thm:main}(b). Even when sets exist, part (a) can leave two possibilities, as the example $(7,10)$ shows.

The next index after Corollary~\ref{cor:range} is $n=76$. The Paley graph of prime order $149=2\cdot75-1$ gives $R(B_{75},B_{75})\ge301$ by \cite[Theorem 1.1]{DL}. Monotonicity and \cite{RS} therefore give
\[
301\le R(B_{75},B_{76})\le303.
\]
A certificate satisfying \eqref{eq:crit} with $m=151$ and $|B|=75$ would give a coloring of $K_{302}$ and prove $R(B_{75},B_{76})=303$. We have no such certificate. The finite range in the corollary gives no conclusion about this case or the conjecture in general.

\section*{Data availability}
The ancillary files provide the $65$ pairs of sets as lists of residues, their checksums, the Lean source and a short Python program that counts the pages on every edge. Version 2 of the author's earlier report \cite{LinV2} also provides further checking programs and the expanded certificates. The present article reorganizes those results and distinguishes earlier determinations from the $36$ pairs discussed here. The S1N search engine is private. The certificates suffice to verify the claims without reproducing the search runs.

\section*{Use of artificial intelligence}
In addition to S1N, the author used the assistants Claude (Anthropic), Codex and GPT (OpenAI) and Gemini (Google). They took part in operating the searches, developing and formalizing the proofs, reviewing the literature, and drafting and revising the text. The author directed the work and takes full responsibility for its content.

\section*{Acknowledgments}
I am especially grateful to William J.\ Wesley for his generous guidance and thoughtful advice on earlier versions of this work. He checked the constructions for $n=64$ and $n=65$ and included them in his table \cite{WesTable}. His suggestions encouraged me to pursue further cases, bring the results together in one article, give more mathematical context, explain the search and S1N, and state that these cases lie outside both his original family and the newer ones. His comments concerned an earlier draft covering $n=64,65,68,73$ and do not imply endorsement of the present article. I thank the authors whose bounds and constructions made this work possible. Any errors are my own.

\appendix
\section{The 36 solutions}\label{app:sets}
Write $a=b-d$ and $m=2b-d$. Expand each hexadecimal digit to four bits, most significant bit first, keeping leading zeros. A $1$ means membership. For $A$, read the first $\lfloor m/2\rfloor$ bits at positions $1,\dots,\lfloor m/2\rfloor$ and add their negatives modulo $m$. For $B$, read the first $m$ bits at positions $0,\dots,m-1$. Discard the trailing padding zeros in each string. In Figure~\ref{fig:petersen}, for instance, $A=\{1,4\}$ is written \texttt{8} and $B=\{0\}$ is written \texttt{80}.

{\footnotesize\renewcommand{\arraystretch}{.965}\setlength{\tabcolsep}{4pt}
\begin{longtable}{@{}cccll@{}}
\caption{Certificates for the $36$ unmarked pairs of Table~\ref{tab:values}.}\label{tab:sets}\\
\toprule
$d$ & $b$ & Value & $A$ & $B$ \\
\midrule
\endfirsthead
\toprule
$d$ & $b$ & Value & $A$ & $B$ \\
\midrule
\endhead
\bottomrule
\endlastfoot
0 & 32 & 129 & \texttt{17073ba5} & \texttt{25d9f7866504d6d2} \\
0 & 35 & 141 & \texttt{19295df30} & \texttt{f87c4cb419c2d32aac} \\
0 & 40 & 161 & \texttt{64155a7ec3} & \texttt{09975e84ee42d9db29c3} \\
0 & 44 & 177 & \texttt{ac42c9e37e1} & \texttt{6722858719afb67595604f} \\
0 & 52 & 209 & \texttt{f1d6476bb0243} & \texttt{e9dde4e94cabc13165e54f4016} \\
0 & 62 & 249 & \texttt{ac9f86d4065a9c74} & \texttt{ccc41bc18b950290e5ed30537d93f7b} \\
1 & 64 & 255 & \texttt{d87d2ced670224e8} & \texttt{a3b665fb518a0ceb0078baa3dee214c6} \\
1 & 65 & 259 & \texttt{2d6986572747f8a2} & \texttt{472d90d7fc6e78f7c06111915b3740d28} \\
1 & 68 & 271 & \texttt{c03949abd075fcd18} & \texttt{923c27739551389c1c75c925b295b7f432} \\
1 & 73 & 291 & \texttt{858217f136cee5596a} & \texttt{e0ea3ac9253471e3ffcd40664e774a21cf410} \\
1 & 78 & 311 & \texttt{ff851e90a4dc8b88e2b0} & \texttt{f96eaf3a5fb20c223d7c910f244e233570d252c} \\
1 & 81 & 323 & \texttt{f3cf9514d8b814af489a} & \texttt{34a4dfd209197f1d4612601fca9e8ee3dc26e3198} \\
1 & 109 & 435 & \texttt{579fd9306d5cf0a8e4087c2791d} & \texttt{73daaa4b1487ea76e691dcad11239a3b7ed97ad1053d613908b6090} \\
2 & 32 & 125 & \texttt{a6f6e018} & \texttt{ae41934af1ad8788} \\
2 & 34 & 133 & \texttt{45e24acf0} & \texttt{f20be2938488f77a0} \\
2 & 36 & 141 & \texttt{a9dec90b0} & \texttt{50cf68384b87bb231c} \\
2 & 38 & 149 & \texttt{e7a45da180} & \texttt{1d56165f60c856227bc} \\
2 & 40 & 157 & \texttt{3e6d65421c} & \texttt{c4130353dfa8666d86ac} \\
2 & 44 & 173 & \texttt{8243f46bcb8} & \texttt{05d6332615a6bb01ab7ccc} \\
2 & 46 & 181 & \texttt{50fcde892e40} & \texttt{8b0803ba9c5bba39ce5cb48} \\
2 & 50 & 197 & \texttt{2cef43b441cb0} & \texttt{622c4d14de05853ebd73f3508} \\
2 & 58 & 229 & \texttt{5c5de2bd625b080} & \texttt{711e2750c18fc84c549edfb6249b4} \\
2 & 62 & 245 & \texttt{03612fd58c37cba0} & \texttt{79c2257acad91d5998c1c5952743d94} \\
2 & 68 & 269 & \texttt{eee0174b0b16e8738} & \texttt{0614c542b285bfcb284d36dcdcde91785c} \\
3 & 35 & 135 & \texttt{70135f4a8} & \texttt{02f31d33156cfa24c} \\
3 & 39 & 151 & \texttt{0eb63d1390} & \texttt{852e39d9fa28b790a24} \\
3 & 40 & 155 & \texttt{6b14587f44} & \texttt{c99d8bcb2d8c202a1bf0} \\
3 & 41 & 159 & \texttt{05b6558cf8} & \texttt{3ec58d02b297c7915c8c} \\
3 & 43 & 167 & \texttt{374a22939f0} & \texttt{0b5e0f3116dee2d0ee888} \\
3 & 44 & 171 & \texttt{456e418bc7c} & \texttt{a4a24c07b59633e34d52e8} \\
3 & 45 & 175 & \texttt{a760f389236} & \texttt{c147eb6ae09ecfc9942414} \\
4 & 36 & 137 & \texttt{6f9606354} & \texttt{940d8244f5de89ca7} \\
4 & 38 & 145 & \texttt{eb4999e05} & \texttt{868e365e502e015ef5} \\
4 & 40 & 153 & \texttt{ac41c966f4} & \texttt{b756527781a08c7c21d} \\
4 & 42 & 161 & \texttt{64435deb07} & \texttt{f061a456d0a8896ecf1b} \\
4 & 44 & 169 & \texttt{21b82f6b354} & \texttt{bbc8869c980be678e0b45} \\
\end{longtable}}

\clearpage
\section{A comparison on smaller instances}\label{app:runs}
We compared the fixed-$A$ tabu search in S1N with our implementation of simulated annealing \cite{Kir} based on the second stage of Turturean's search \cite{Tur}. We used eight previously solved cases with $d=1$. For each $b$, both programs received the same two sets $A$ selected with S1N. Each program made twelve runs using different seeds on one core of the same processor. We fixed the sizes, time budgets and measures before the runs. The budgets were about $120$ seconds per method and size up to $b=37$ and about $540$ seconds from $b=40$ onward.

\begin{center}
\small
\begin{tabular}{@{}r rr rr@{}}
\toprule
 &\multicolumn{2}{c}{S1N tabu search}&\multicolumn{2}{c}{Simulated annealing}\\
\cmidrule(lr){2-3}\cmidrule(l){4-5}
$b$ & Hits & Seconds & Hits & Seconds\\
\midrule
24 & 700,521 & 122.3 & 165,154 & 120.0\\
29 & 526,045 & 121.5 & 29,874 & 120.0\\
32 & 102,129 & 121.3 & 3,145 & 120.0\\
37 & 12,031 & 122.4 & 333 & 120.0\\
40 & 6,794 & 538.8 & 160 & 540.0\\
44 & 313 & 546.4 & 3 & 540.0\\
45 & 711 & 543.0 & 5 & 540.0\\
48 & 19 & 541.0 & 0 & 540.0\\
\bottomrule
\end{tabular}
\end{center}

A hit is a visit to a solution and may repeat an earlier coloring. The times are accumulated elapsed seconds on a single core. The comparison concerns only the search over $B$. The choice of $A$ may favor S1N, which had also received substantially more tuning and used processor-specific optimizations. Only two choices of $A$ were tested per size. These observations do not establish a general performance advantage or predict the cost of the seven larger cases.


\begin{thebibliography}{99}
\bibitem{RS} C. C. Rousseau and J. Sheehan, \emph{On Ramsey numbers for books}, J. Graph Theory 2 (1978), 77--87. \href{https://doi.org/10.1002/jgt.3190020110}{doi:10.1002/jgt.3190020110}.

\bibitem{Rad} S. P. Radziszowski, \emph{Small Ramsey numbers}, Electron. J. Combin., Dynamic Survey DS1.18 (2026). \href{https://doi.org/10.37236/21}{doi:10.37236/21}.

\bibitem{Wes} W. J. Wesley, \emph{Lower bounds for book Ramsey numbers}, Discrete Math. 349(5) (2026), 114913. \href{https://doi.org/10.1016/j.disc.2025.114913}{doi:10.1016/j.disc.2025.114913}.

\bibitem{CW} S. Chung and W. J. Wesley, \emph{Constructions for nearly diagonal book Ramsey numbers} (2026). \href{https://arxiv.org/abs/2610.36522v1}{arXiv:2610.36522v1}.

\bibitem{WesTable} W. J. Wesley, \emph{Combinatorial data}, table of \(R(B_{n-1},B_n)\) for \(n\le200\), consulted on 30 December 2026. \href{https://sites.google.com/view/wjwesley/combinatorial-data}{Table}.

\bibitem{LMPV} B. Lidický, G. McKinley, F. Pfender and S. Van Overberghe, \emph{Small Ramsey numbers for books, wheels, and generalizations}, Electron. J. Combin. 32(4) (2025), P4.64. \href{https://doi.org/10.37236/13577}{doi:10.37236/13577}.

\bibitem{Tur} D. Turturean, \emph{Summary of new results on the Ramsey numbers for book graphs open problem}, public progress report (2026). \href{https://docs.google.com/document/d/1VinXOiMov2v-Y27GTJwoAECywv2a34MH4E8qa712zJY}{Google Docs}.

\bibitem{Ayb} B. Aybar, \emph{New results on book Ramsey numbers \(R(B_{n-1},B_n)\)}, public repository (2026). \href{https://github.com/baybar1507/book-ramsey-numbers}{baybar1507/\allowbreak book-ramsey-numbers}.

\bibitem{Bha} D. Bhattacharjee, \emph{Book Ramsey numbers \(R(B_{57},B_{58})=231\) and \(R(B_{66},B_{67})=267\): data, checks, search and Lean 4 proofs} (2026). \href{https://doi.org/10.5281/zenodo.23393415}{doi:10.5281/\allowbreak zenodo.23393415}.

\bibitem{CDW} S. Chung, W. Du and W. J. Wesley, \emph{Autonomous mathematical discovery in an open-world multi-agent environment} (2026). \href{https://arxiv.org/abs/2608.23691}{arXiv:2608.23691}.

\bibitem{Ard5q} D. Ardila, \emph{Quartic-coset constructions for composite nearly diagonal book Ramsey numbers}, public repository (2026). \href{https://github.com/nihilist-narwhal/book-ramsey-5q}{nihilist-narwhal/\allowbreak book-ramsey-5q}.

\bibitem{Li} V. Li, \emph{Two exact book Ramsey numbers}, public repository (2026). \href{https://github.com/VictorLiwentao/book-ramsey-103-183}{VictorLiwentao/\allowbreak book-ramsey-103-183}.

\bibitem{ArdD} D. Ardila, \emph{Unconditional infinite families of diagonal and off-diagonal book Ramsey numbers}, public repository (2026). \href{https://github.com/nihilist-narwhal/book-ramsey-diag}{nihilist-narwhal/\allowbreak book-ramsey-diag}.

\bibitem{ArdO} D. Ardila, \emph{Sharp bounds, universal partial-spread families, and extremal dichotomies for off-diagonal book Ramsey numbers}, public repository (2026). \href{https://github.com/nihilist-narwhal/book-ramsey-offdiag}{nihilist-narwhal/\allowbreak book-ramsey-offdiag}.

\bibitem{Hen} A. Henriksson, \emph{Two cyclic blocks for book Ramsey numbers at gaps five and six} (2026). \href{https://doi.org/10.5281/zenodo.25566059}{doi:10.5281/\allowbreak zenodo.25566059}. See also \emph{Seven book Ramsey numbers at a difference of five pages}. \href{https://doi.org/10.5281/zenodo.25566031}{doi:10.5281/\allowbreak zenodo.25566031}.

\bibitem{LinNotes} J. L. Linares, Zenodo reports (December 2026). On 19 December, \href{https://doi.org/10.5281/zenodo.25422277}{$255$ (25422277)} and \href{https://doi.org/10.5281/zenodo.25432296}{$259$ (25432296)}. On 26 December, \href{https://doi.org/10.5281/zenodo.25654939}{$271$ (25654939)} and \href{https://doi.org/10.5281/zenodo.25673002}{$291$ (25673002)}. On 28 December, \href{https://doi.org/10.5281/zenodo.25727746}{$311$, $323$ and $435$ (25727746)}, \href{https://doi.org/10.5281/zenodo.25731471}{$17$ pairs with $d=0,2$ (25731471)} and \href{https://doi.org/10.5281/zenodo.25735820}{$27$ pairs with $d=3,4$ (25735820)}. Of the last $27$ pairs, $15$ also appear in \cite{Late52}.

\bibitem{Par} T. D. Parsons, \emph{Ramsey graph theory}, in Selected Topics in Graph Theory, Academic Press (1978), 361--384. Cited by V. Nikiforov and C. C. Rousseau, \emph{A note on Ramsey numbers for books}, J. Graph Theory 49 (2005), 168--176. \href{https://arxiv.org/abs/math/0405175}{arXiv:math/0405175}.

\bibitem{Late52} latenights054, \emph{52 book Ramsey certificates and a Hadamard criterion at gap three} (2026). \href{https://doi.org/10.5281/zenodo.25462864}{doi:10.5281/\allowbreak zenodo.25462864}.

\bibitem{Max} 9vhwud-max, \emph{book-ramsey-certificates}, public repository (17 December 2026). \href{https://github.com/9vhwud-max/book-ramsey-certificates}{9vhwud-max/\allowbreak book-ramsey-certificates}.

\bibitem{DL} L. Dai and Q. Lin, \emph{Book Ramsey numbers via algebraic constructions} (2026). \href{https://arxiv.org/abs/2606.07214}{arXiv:2606.07214}.

\bibitem{Laser} Laserbear, \emph{Prove upper bounds for book Ramsey numbers in Lean}, in Leaps in Bounds (2026). \href{https://github.com/daniel-munro/leaps-in-bounds/pull/589}{daniel-munro/\allowbreak leaps-in-bounds/pull/589}.

\bibitem{TM} Truth Mines, \emph{Classify gap-four book Ramsey obstructions on 4a+9 vertices}, public repository (2026). \href{https://github.com/tomato414941/truth-mines/pull/249}{tomato414941/\allowbreak truth-mines/pull/249}.

\bibitem{Goo} A. W. Goodman, \emph{On sets of acquaintances and strangers at any party}, Amer. Math. Monthly 66 (1959), 778--783. \href{https://doi.org/10.1080/00029890.1959.11989408}{doi:10.1080/00029890.1959.11989408}.

\bibitem{BvM} A. E. Brouwer and H. Van Maldeghem, \emph{Strongly Regular Graphs}, Cambridge University Press (2022). \href{https://doi.org/10.1017/9781009057226}{doi:10.1017/9781009057226}.

\bibitem{vLS} J. H. van Lint and J. J. Seidel, \emph{Equilateral point sets in elliptic geometry}, Indag. Math. 28 (1966), 335--348. \href{https://doi.org/10.1016/S1385-7258\%2866\%2950038-5}{doi:10.1016/S1385-7258(66)50038-5}.

\bibitem{Lean} L. de Moura and S. Ullrich, \emph{The Lean 4 theorem prover and programming language}, in Automated Deduction, CADE 28 (2021), 625--635. \href{https://doi.org/10.1007/978-3-030-79876-5_37}{doi:10.1007/978-3-030-79876-5\_37}.

\bibitem{mathlib} The mathlib Community, \emph{The Lean mathematical library}, in Proc. CPP (2020), 367--381. \href{https://doi.org/10.1145/3372885.3373824}{doi:10.1145/3372885.3373824}.

\bibitem{Ham} C. Hamilton, \emph{Exact book and quadrilateral-book Ramsey numbers via spectral moment obstructions and formal verification} (2026). \href{https://doi.org/10.5281/zenodo.25657400}{doi:10.5281/\allowbreak zenodo.25657400}, and deposits \href{https://doi.org/10.5281/zenodo.25467818}{25467818}, \href{https://doi.org/10.5281/zenodo.25669197}{25669197}, \href{https://doi.org/10.5281/zenodo.25687384}{25687384}, \href{https://doi.org/10.5281/zenodo.25694288}{25694288} and \href{https://doi.org/10.5281/zenodo.25722362}{25722362}.

\bibitem{Leaps} Leaps in Bounds, public repository of verified bounds (2026). \href{https://github.com/daniel-munro/leaps-in-bounds}{daniel-munro/\allowbreak leaps-in-bounds}.

\bibitem{Kov} A. Koval\textquotesingle, \emph{Book and \(K_{2,n}\) Ramsey numbers from conference graphs}, version 1.1 (24 December 2026). \href{https://doi.org/10.5281/zenodo.25564757}{doi:10.5281/\allowbreak zenodo.25564757}.

\bibitem{Sze} G. Szekeres, \emph{Tournaments and Hadamard matrices}, Enseign. Math. (2) 15 (1969), 269--278.

\bibitem{Glo} F. Glover, \emph{Tabu search, part I}, ORSA J. Comput. 1 (1989), 190--206. \href{https://doi.org/10.1287/ijoc.1.3.190}{doi:10.1287/ijoc.1.3.190}.

\bibitem{Met} N. Metropolis, A. W. Rosenbluth, M. N. Rosenbluth, A. H. Teller and E. Teller, \emph{Equation of state calculations by fast computing machines}, J. Chem. Phys. 21 (1953), 1087--1092. \href{https://doi.org/10.1063/1.1699114}{doi:10.1063/1.1699114}.

\bibitem{LinV2} J. L. Linares, \emph{A unified criterion for book Ramsey numbers and 36 new values}, version 2, Zenodo (29 December 2026). \href{https://doi.org/10.5281/zenodo.25760493}{doi:10.5281/zenodo.25760493}.

\bibitem{Kir} S. Kirkpatrick, C. D. Gelatt Jr. and M. P. Vecchi, \emph{Optimization by simulated annealing}, Science 220 (1983), 671--680. \href{https://doi.org/10.1126/science.220.4598.671}{doi:10.1126/science.220.4598.671}.

\end{thebibliography}
\end{document}